\documentclass[pdflatex,sn-mathphys-num]{sn-jnl}
\usepackage[T1]{fontenc}
\usepackage{lmodern}
\usepackage{amsmath,amssymb,amsthm}
\usepackage{xcolor,graphicx,microtype,booktabs}
\hypersetup{hidelinks,pdftitle={The joint spectrum of three exponents in degree two},
 pdfauthor={Nurdaulet Shynarbek, Shirali Kadyrov, Muhammad Ateeq Tahir, Alibek Orynbassar}}
\newcommand{\K}{\mathbb Q}
\newcommand{\Z}{\mathbb Z}
\newcommand{\G}{\mathrm{SL}_2}
\newcommand{\tr}{\operatorname{tr}}
\newcommand{\eps}{\varepsilon}
\theoremstyle{thmstyleone}
\newtheorem{theorem}{Theorem}
\newtheorem{lemma}[theorem]{Lemma}
\newtheorem{proposition}[theorem]{Proposition}
\newtheorem{corollary}[theorem]{Corollary}
\allowdisplaybreaks[2]
\newcommand{\as}{\asymp}
\newcommand{\qq}{\mathcal Q}
\newcommand{\rat}{\mathcal R}
\newcommand{\Res}{\operatorname{Res}}
\begin{document}
\title[Joint spectrum in degree two]{The joint spectrum of three exponents in degree two}
\author*[1]{\fnm{Nurdaulet} \sur{Shynarbek}}\email{n.shynarbek@innotech.edu.kz}
\author[2]{\fnm{Shirali} \sur{Kadyrov}}\email{s.kadyrov@ajman.ac.ae}
\author[3]{\fnm{Muhammad Ateeq} \sur{Tahir}}\email{ateeq.tahir@narxoz.kz}
\author[4]{\fnm{Alibek} \sur{Orynbassar}}\email{alibek.orynbassar@sdu.edu.kz}
\affil*[1]{\orgname{University of Innovation and Technology}, \orgaddress{\city{Almaty}, \country{Kazakhstan}}}
\affil[2]{\orgdiv{Department of Mathematics and Sciences}, \orgname{Ajman University}, \orgaddress{\city{Ajman}, \country{United Arab Emirates}}}
\affil[3]{\orgdiv{School of Digital Technologies}, \orgname{Narxoz University}, \orgaddress{\city{Almaty}, \country{Kazakhstan}}}
\affil[4]{\orgdiv{Department of Pedagogy of Natural Sciences}, \orgname{SDU University}, \orgaddress{\city{Kaskelen}, \country{Kazakhstan}}}

\abstract{We determine the joint spectrum of the Diophantine exponents $w_2$, $w_2^*$ and $\lambda_2$ on transcendental real numbers, answering three questions of Bugeaud in degree two. For each finite $w_2$, every value of $\lambda_2$ allowed by Khintchine's transference inequalities occurs. Prescribing $w_2^*$ restricts the upper endpoint. For instance, $w_2=3$ and $w_2^*=2$ give exactly the interval $[3/5,11/16]$ for $\lambda_2$, so $w_2^*=2$ does not force $w_2=2$. We also determine the minimum of $\lambda_2$ when the irrationality exponent, $w_2$ and $w_2^*$ are fixed. The set attaining this minimum has the same Hausdorff dimension as the corresponding level set without the simultaneous condition, and has packing dimension one. The constructions use counting estimates for pairs of binary quadratic forms with prescribed discriminant ranges.}
\maketitle

\section{Introduction}\label{sec:intro}
For $w_2=3$, Khintchine's transference inequalities allow $3/5\le\lambda_2\le1$, and every value in this interval occurs. If one also requires $w_2^*=2$, the upper endpoint drops to $11/16$. The purpose of this paper is to explain this phenomenon by determining the joint behaviour of the three exponents involved.

The three exponents measure approximation by integer polynomials, by real algebraic numbers, and by simultaneous rational approximations to $x$ and $x^2$. As Schleischitz \cite{SchEq} observes, transference provides the main general comparison between polynomial and simultaneous approximation to successive powers. Bugeaud posed the problems of determining which triples of these exponents occur, whether every pair compatible with transference occurs, and whether $w_n^*=n$ implies $w_n=n$. We answer Problems 9.4, 9.5 and 9.6 of the \href{https://arxiv.org/abs/1502.03052}{arXiv version} of his survey \cite{B16} in degree two.

Let $H(P)$ be the maximum absolute coefficient of an integral polynomial $P$. For an algebraic number $y$, let $H(y)$ be the height of its primitive minimal polynomial with positive leading coefficient. We take $x\in(0,1)$ transcendental. Translation by an integer $n$ changes heights by bounded factors and sends $(q,p,r)$ to $(q,p+nq,r+2np+n^2q)$, so the simultaneous errors also change by bounded factors. For heights greater than one put
\[
 t_x(y)=-\frac{\log |x-y|}{\log H(y)},\qquad
 a_x(P)=-\frac{\log |P(x)|}{\log H(P)} .
\]
Taking upper limits as height tends to infinity, put
\[
 m=\limsup_{y\in\K}t_x(y),\qquad
 v=\limsup_{1\le\deg y\le2}t_x(y),\qquad
 w=\limsup_{\deg P\le2}a_x(P).
\]
Here $y$ is real algebraic and $P$ is nonzero and integral. Thus $m=1+w_1$ is the irrationality exponent, $v=1+w_2^*$ and $w=w_2$.

Put $U=1+\lambda_2$, where $\lambda_2$ is the supremum of $\ell$ such that
\[
 \max\{|qx-p|,|qx^2-r|\}<q^{-\ell}
\]
for infinitely many positive integers $q$ and integers $p,r$. It suffices to use primitive triples, since division by the common divisor improves the inequalities and the reduced denominators must be unbounded.

\begin{theorem}\label{th:allthree}
For finite exponents the joint spectrum consists precisely of
\[
 v\ge3,\qquad v-1\le w\le v,\qquad
 U_0=\frac{2(w+1)}{w+2}\le U\le U_*.
\]
For $v\ge4$ put $U_*=v/2$. For $3\le v<4$ put $C=(v-1)w+1$ and
\[
 U_*=\min\left\{2,\ \frac{v(C+v-1)}{C+v^2},\ \frac{v-1+2C/(w+1)}{v}\right\}.
\]
In the extended reals the additional triples have $w=v=\infty$ and $2\le U\le\infty$.
\end{theorem}

The conditions $v\ge3$ and $v-1\le w\le v$ are classical, and $U\ge U_0$ is Khintchine's lower inequality. The new content is that $U_*$ is the exact upper endpoint and that the whole interval occurs. For $v=w=3$, we have $C=7$, $U_0=8/5$ and $U_*=\min\{2,27/16,11/6\}=27/16$, so $\lambda_2$ ranges exactly over $[3/5,11/16]$, whereas Khintchine's upper inequality would allow $\lambda_2$ up to $1$. Here $w_2^*=2$ while $w_2=3$, which answers Problem 9.6 negatively for $n=2$. Bugeaud showed that the difference $w_2-w_2^*$ takes every value in $[0,1]$ \citep[Theorem 4.3]{B12}, and gave an explicit family with $w_2=t$ and $w_2^*=t-1$ for every $t\ge(5+\sqrt{17})/2$ \citep[Theorem 4.1]{B12}. The dimension of each level set of $\lambda_2$ in this example is computed at the end of Section~\ref{sec:upper-range}.

The triples $(c^2,bc,b^2)$ arising from rational approximations $b/c$ give the additional lower bound $\lambda_2\ge(m-2)/2$. This is the case $k=1$, $n=2$ of Bugeaud's inequality $\lambda_{kn}\ge(\lambda_k-n+1)/n$ \citep[Lemma 1]{B10}. When $\lambda_2>1$ it is an equality, $m=2+2\lambda_2$, by Schleischitz \cite[Theorem 1.6]{SchSpectrum}. We reprove both facts in Section~\ref{sec:elementary}.

We write $\widehat w_2$ for the supremum of $\gamma$ such that, for every sufficiently large $X$, some nonzero integral polynomial $P$ of degree at most two satisfies $H(P)\le X$ and $|P(x)|\le X^{-\gamma}$. Let $\mathcal E(m,v,w)$ consist of the transcendental $x\in(0,1)$ with $m(x)=m$, $v(x)=v$ and $w_2(x)=w$.
\begin{theorem}\label{main}
Let $m,v,w$ be finite with $2\le m\le v$, $v\ge3$ and $v-1\le w\le v$. Put
\[
 L=\max\left\{\frac{w}{w+2},\frac{m-2}{2}\right\},\qquad
 s=\min\left\{\frac2m,\frac{1+2(v-w)}v\right\}.
\]
The minimum of $\lambda_2$ on $\mathcal E(m,v,w)$ equals $L$. Both $\mathcal E(m,v,w)$ and its subset attaining the minimum have Hausdorff dimension $s$ and packing dimension one. These dimensions persist on imposing $\widehat w_2=2$.
\end{theorem}
The lower bound $\lambda_2\ge L$ combines the two inequalities just mentioned. Theorem~\ref{main} shows that it is attained, and on a set of full dimension in $\mathcal E(m,v,w)$. For $w=v-1$ and $m=2$ the dimension agrees with the classical value $3/v$ for approximation by algebraic numbers of degree at most two \cite{BS70,Bernik83}.

\begin{corollary}\label{pair}
For every finite $w\ge2$, the possible simultaneous exponents with $w_2=w$ form the whole interval
\[
                  \frac{w}{w+2}\le\lambda_2\le\frac{w-1}{2}.
\]
Every value occurs with $w_2^*=w$ and $\widehat w_2=2$. For a prescribed $\lambda$ in this interval, the resulting set has Hausdorff dimension at least $\min\{3/(w+1),1/(1+\lambda)\}$.
\end{corollary}
For $n=2$ the interval in Corollary~\ref{pair} is exactly the range allowed by Khintchine's inequalities. Together with the last sentence of Theorem~\ref{th:allthree}, which covers $w_2=\infty$, this answers Problem 9.5 for $n=2$.

For finite $v,w$ as in Theorem~\ref{th:allthree} let $D_{v,w}(\lambda)$ be the Hausdorff dimension of the set with these exponents and $\lambda_2=\lambda$. Put $S=[1+2(v-w)]/v$ and $\lambda_0=w/(w+2)$.
\begin{corollary}\label{triple}
We have $D_{v,w}(\lambda_0)=S$. For $\lambda_0\le\lambda\le v/2-1$,
\[
 \min\{S,1/(1+\lambda)\}\le D_{v,w}(\lambda)\le S ,
\]
with equality on the left if $\lambda\ge1$. For $v\ge4$ this interval covers the spectrum, and the bounds determine the dimension throughout if $S\le1/2$. This holds in particular for $w_2^*\ge5$.
\end{corollary}

Without restrictions on $w_2$ and $w_2^*$, the level set of $\lambda_2=\lambda$ has dimension $(2-\lambda)/(1+\lambda)$ for $1/2\le\lambda\le1$ by the planar curve estimates of Beresnevich, Dickinson and Velani \cite{BDV} and Vaughan and Velani \cite{VV}. For $\lambda>1$ its dimension is $1/(1+\lambda)$ \citep[Corollary 1.8]{SchSpectrum}. Thus, for $1\le\lambda\le v/2-1$, Corollary~\ref{triple} gives
\[
 D_{v,w}(\lambda)=\min\{S,1/(1+\lambda)\}.
\]
The prescribed quadratic exponents leave the unrestricted dimension unchanged exactly when $S\ge 1/(1+\lambda)$. For $\lambda_0\le\lambda\le1$, the planar curve bound also gives $D_{v,w}(\lambda)\le(2-\lambda)/(1+\lambda)$.

Baker \cite{Baker} and Bugeaud \cite{B04,B12} studied the difference $w_2-w_2^*$. In some of his constructions Bugeaud determined both exponents explicitly. These constructions did not prescribe $\lambda_2$. Schleischitz \cite{SchSpectrum,SchEq} studied the joint behaviour of the exponents $(\lambda_n)$ and their relation to Mahler's classification. The main difficulty here is to prescribe both $w_2$ and $w_2^*$ when $\lambda_2\le1$.

The proof separates simultaneous approximations according to whether $p^2-qr$ vanishes. In the first case a primitive triple comes from a reduced fraction. Section~\ref{sec:boundary} combines such fractions with quadratic roots in a Cantor construction to attain the minimum in Theorem~\ref{main}. For $U>\max\{U_0,v/2\}$ the defect is nonzero. In Section~\ref{sec:upper-range} two integral polynomials orthogonal to the triple give the upper bound, and powers of $3+2\sqrt2$ yield the converse construction. Section~\ref{sec:pairs} supplies the counting estimates for pairs of forms; these are related to work of Bir\'o \cite{Bir24,Biro}. Implied constants may depend on the fixed exponents.

\section{Preliminary results}\label{sec:elementary}
This section collects the facts used in both constructions: the relations between the exponents, the transference inequalities, two lattice lemmas for the plane orthogonal to a triple, and the counting estimates. Write $u$ and $\pi_2$ for the upper limits of $t_x(y)$ over real quadratic irrationals and of $a_x(P)$ over primitive irreducible quadratics, respectively. Write $D(y)$ for the discriminant of the primitive minimal polynomial of $y$. A nonreal quadratic root has imaginary part of modulus at least $1/(2H)$ at height $H$, so cannot affect the exponents here.

For $d=1,2$ place the $(Q+1)^d$ fractional parts of $\sum_{j=1}^d a_jx^j$, $0\le a_j\le Q$ integral, into $Q^d$ equal intervals. Two fall together, so subtraction gives a nonzero polynomial of degree at most $d$, height at most $dQ+1$ and value of modulus $\le Q^{-d}$. For $d=1$ this gives $|x-r/q|\le1/(qQ)\le q^{-2}$ with $1\le q\le Q$. The reduced denominators are unbounded, so $m\ge2$. For $d=2$ take $Q=\lfloor T/3\rfloor$. The least absolute value $E(T)$ among nonzero integral polynomials of degree at most two and height $\le T$ then satisfies $E(T)\ll T^{-2}$.

For integral linear polynomials $F,G$ we will need
\begin{equation}\label{eq:product}
 \tfrac12 H(F)H(G)\le H(FG)\le 2H(F)H(G).
\end{equation}
Normalize each factor to height one. If the largest coefficients are
in the same position, their product is a coefficient. Otherwise,
up to signs and interchange, the factors are $X+b$ and $aX+1$ with
$|a|,|b|\le1$. Either a leading or constant coefficient has modulus
at least $1/2$ or $|1+ab|\ge3/4$. This proves the lower bound,
and the upper bound follows by multiplication.

For real quadratic irrationals put $b(y)=\log\sqrt{D(y)}/\log H(y)$ at heights above one. Its limit points lie in $[0,1]$ since $1\le D(y)\le5H(y)^2$.

\begin{lemma}\label{lem:rates}
For transcendental \(x\), we have \(m\ge2,\ u\ge3,\ u-1\le \pi_2\le u\), with inequalities interpreted in the extended reals. Also
\begin{equation}\label{eq:max}
             v=\max\{m,u\},\qquad w_2=\max\{m-1,\pi_2\}.
\end{equation}
If \(P=AX^2+LX+C\) with \(A\ne0\) is primitive and irreducible, \(H=H(P)\) is large and \(|P(x)|\le H^{-3/2}\), it has a closest real root \(y\) satisfying
\begin{equation}\label{eq:taylor}
              a_x(P)=t_x(y)-b(y)+O(1/\log H).
\end{equation}
\end{lemma}
\begin{proof}
The bound $u\ge3$ is Schleischitz's exact-degree refinement \cite[Theorem 1.1]{Sch} of Davenport and Schmidt \cite{DS}. At a root $y$ close to $x$, the mean value theorem gives $|P(x)|\ll H|x-y|$, hence $\pi_2\ge u-1$. Conversely, if $|P(x)|\le H^{-3/2}$ then $P'(x)^2=D+4AP(x)=D+o(1)$. The nonzero integer $D$ is positive. Rationalizing the nearer root gives
\[
 |x-y|=\frac{2|P(x)|}{|P'(x)|+\sqrt D}\asymp |P(x)|/\sqrt D .
\]
This proves \eqref{eq:taylor} and hence $\pi_2\le u$, since $\pi_2\ge2$.

Separating degrees gives the first maximum. For $F=qX-r$ primitive and $r/q$ near $x$, $|F(x)|=|q||x-r/q|$ and $|q|\asymp H(F)$. Other roots give values bounded away from zero. The linear exponent is therefore $m-1$. For finite $m$ we have $|F(x)|\gg_{x,\epsilon}H(F)^{1-m-\epsilon}$ for each $\epsilon>0$. Multiplication and \eqref{eq:product} give the same bound for split quadratics. Content cannot improve a positive exponent, proving the second maximum. If either term is infinite its own subsequence suffices.
\end{proof}
Next we prove the transference inequalities and the two facts about rational approximation stated in the introduction. For the lower transference bound, take $0<\tau<w$ and $F=C+LX+AX^2$ of arbitrarily large height $H$ with $|F(x)|<H^{-\tau}$. Write $F(x)=C+B_1z_1+B_2z_2$ by ordering $x,x^2$ so that $|B_1|\ge|B_2|$. Then $|B_1|\gg H$ since $|C|\le2|B_1|+1$.

Put $N=\lceil H^{1+\tau/2}\rceil$. For $0\le n\le N$ record the integer
\[
 nC+B_1\lfloor nz_1\rfloor+B_2\lfloor nz_2\rfloor
\]
and the interval containing $\{nz_2\}$ in a partition of $[0,1)$ into $\lfloor N/(10H)\rfloor$ equal parts. The integer has modulus $\le NH^{-\tau}+2H\le3H$ for large $H$. There are at most $(6H+1)\lfloor N/(10H)\rfloor<N+1$ records, so two agree. Subtracting, we obtain $1\le q\le N$ and integers $r_j$ with
\[
 |qz_2-r_2|\ll H/N,\qquad
 B_1(qz_1-r_1)=qF(x)-B_2(qz_2-r_2).
\]
Thus the other error is $O(NH^{-1-\tau}+H/N)=O(N^{-\tau/(\tau+2)})$. The denominators are unbounded by irrationality. As $q\le N$, letting $\tau$ tend to $w$ gives $\lambda_2\ge w/(w+2)$, with limit one if $w=\infty$.

A reduced rational $b/c$ with error below $c^{-t}$ gives the triple $(c^2,bc,b^2)$ with errors $O(c^{2-t})$. This proves $\lambda_2\ge(m-2)/2$. Conversely if $\lambda_2>1$, take any $1<\ell<\lambda_2$. The integer $p^2-qr=(p-qx)(p+qx)+q(qx^2-r)$ is $O(q^{1-\ell})$, hence zero eventually. On reducing $p/q=b/c$, one has $r=qb^2/c^2\in\Z$, so $\gcd(b,c)=1$ gives $c^2\mid q$, and
\[
 |x-b/c|<q^{-1-\ell}\le c^{-2-2\ell}.
\]
The reduced denominators are unbounded. Thus $m=2+2\lambda_2$ for $\lambda_2>1$, as in the degree two case of Schleischitz \cite{SchSpectrum}.

\begin{lemma}\label{short-normal}
Let $\mathbf n=(q,p,r)$, $q>0$, have both simultaneous errors at most $q^{-\ell}$, where $\ell>0$. There is a primitive polynomial $F$ with coefficient vector perpendicular to $\mathbf n$ and
\[
             h=H(F)\ll\sqrt q,\qquad |F(x)|\ll hq^{-1-\ell}.
\]
Consequently $1+2\lambda_2\le w$.
\end{lemma}
\begin{proof}
There are $(\lfloor\sqrt q\rfloor+1)^2>q$ pairs $0\le j,k\le\lfloor\sqrt q\rfloor$. Two give the same residue of $jp+kr$ modulo $q$. Their difference $(L,A)$ is nonzero. Set $C=-(Lp+Ar)/q$. This integer has modulus $O(\sqrt q)$ since $p,r=O(q)$. Divide all three coefficients by their common divisor. For the resulting primitive polynomial the exact identity
\[
 qF(x)=L(qx-p)+A(qx^2-r)
\]
gives the stated bound. Along any infinite sequence with $q\to\infty$, bounded $h$ would force one nonzero polynomial to vanish at $x$. Thus $h\to\infty$. The inequality $q\gg h^2$ gives $|F(x)|\ll h^{-1-2\ell}$. Let $\ell$ increase to $\lambda_2$.
\end{proof}

\begin{lemma}\label{plane-basis}
Let $\mathbf n=(q,p,r)$ be primitive with $q>0$ and $|p|+|r|\ll q$. Identify $F=C+LX+AX^2$ with $(C,L,A)$. If $F$ is primitive and perpendicular to $\mathbf n$, one can choose $G$ so that $F,G$ are an integral basis of $\mathbf n^\perp\cap\Z^3$ and
\[
 F\times G=\mathbf n,\qquad
 \|\operatorname{proj}_{F}G\|\le \|F\|/2,\qquad
 \|G-\operatorname{proj}_F G\|=\|\mathbf n\|/\|F\|.
\]
If $F$ has least nonzero Euclidean length in this lattice then $H(F)H(G)\asymp q$ and $H(F)\ll\sqrt q$.
\end{lemma}
\begin{proof}
Choose an integral vector $z$ with $F\cdot z=1$ by the Euclidean algorithm. Put $G_0=\mathbf n\times z$. The vector triple product gives $F\times G_0=\mathbf n$. For any integral vector $aF+bG_0$, the products $F\times(aF+bG_0)=b\mathbf n$ and $(aF+bG_0)\times G_0=a\mathbf n$ are integral. As $\mathbf n$ is primitive, $a,b$ are integers. Subtract from $G_0$ the nearest integral multiple of $F$ in the direction of its projection. This preserves the cross product and gives the first length bound. The area formula gives the second. For a shortest $F$ we have $\|G\|\ge\|F\|$, so the absolute cosine of the angle is at most $1/2$. Finally $H(F)\le\|F\|\le\sqrt3H(F)$, and likewise for $G$.
\end{proof}

For any polynomial $P=C_P+L_PX+A_PX^2$ in this plane,
\begin{equation}\label{plane-eval}
 q^2P(p/q)=A_P(p^2-qr).
\end{equation}
Indeed $qC_P+pL_P=-rA_P$.
\medskip\label{sec:count}
We finally state the counting estimates. Proposition~\ref{prop:pair} and the quadratic part of Lemma~\ref{lem:local} are proved in Section~\ref{sec:pairs}. For these estimates restrict the real centres to $[-2,3]$. For fixed comparison constants $0<c_*<1<C_*$ and $H\ge2$, $1\le R\le C_*H$, put
\[
\begin{aligned}
 \qq(H,R)&=\{y:\deg y=2,\ c_*H\le H(y)\le C_*H,\ c_*R\le\sqrt{D(y)}\le C_*R\},\\
 \rat(H)&=\{y\in\K:c_*H\le H(y)\le C_*H\}.
\end{aligned}
\]
Write \(N(\qq(H,R))=HR^2,\ N(\rat(H))=H^2\) for the size parameters. Implied constants may depend on $c_*,C_*$. Dyadic parameters are powers of two.
\begin{proposition}\label{prop:pair}
Let \(\mathcal U,\mathcal V\) be any two of the families above at heights \(H,B\), respectively. Write \(N_1=N(\mathcal U),N_2=N(\mathcal V)\). For \(0<d\le1\) and every \(\eps>0\),
\begin{equation}\label{eq:pair}
 \#\{(y,z)\in\mathcal U\times\mathcal V:0<|y-z|\le d\}
       \ll_\eps (HB)^\eps N_1N_2d .
\end{equation}
The estimate is uniform in both discriminant parameters.
\end{proposition}

For Lemma~\ref{lem:local} we fix the absolute constants $c_*,C_*$ given in Section~\ref{sec:pairs}. The threshold for $H$ may depend on $I$ but is uniform in $R$. In applications of Proposition~\ref{prop:pair} we may decrease $c_*$ and increase $C_*$ by fixed factors to include all the height and discriminant ranges under consideration.
\begin{lemma}\label{lem:local}
Let $I\subset(0,1)$ be an interval of positive length. For all sufficiently large $H$ depending on $I$ and every $1\le R\le H$, its middle half contains
\begin{itemize}
\item $\gg |I|HR^2$ members of $\qq(H,R)$ separated by $1/(HR^2)$ whose primitive leading coefficients have size $\asymp H$,
\item $\gg |I|H^2$ reduced fractions with denominators in $[H/2,H]$, separated by $1/H^2$.
\end{itemize}
The implied constants are absolute.
\end{lemma}
For the rational assertion we count coprime pairs. In an interval $J$ of length $|I|/2$ the number of pairs $p,q$ with $p/q\in J$ and $H/2<q\le H$ before imposing coprimality is $3|J|H^2/8+O(H)$. Subtract the same counts at $H/d$ for $2\le d\le H$. Since $\sum_{d\ge2}d^{-2}\le1/4+\int_2^\infty t^{-2}\,dt=3/4$, a fixed proportion remains up to $O(H\log H)$. Cross multiplication gives the separation. For a fixed rectangle of positive area in the positive quadrant the same argument gives $\gg H^2$ coprime pairs in its dilation by $H$, starting with area times $H^2+O(H)$ before subtraction.

\section{The least simultaneous exponent}\label{sec:boundary}
Fix $m,v,w$ as in Theorem~\ref{main}. By \eqref{eq:taylor}, obtaining $|x-y|=H^{-v+o(1)}$ and $|P(x)|=H^{-w+o(1)}$ for the minimal polynomial $P$ of $y$ requires $\sqrt{D(y)}=H^{v-w+o(1)}$. Counting roots at this scale gives the second term in $s$. We first bound the Hausdorff dimension from above. We then construct a measure on points with the prescribed exponents, and finally show that almost every such point has $\lambda_2=L$.

\label{sec:cover}There are \(O(H^2)\) rational centres by counting numerator and denominator. For quadratics fix the middle coefficient \(L\) and discriminant \(D\). The equation \(4AC=L^2-D\ne0\) leaves at most \(2\tau(|L^2-D|)\) choices of the other coefficients, where \(\tau\) counts positive divisors. The nonzero assertion follows from irreducibility. For every \(\eps>0\) the divisor bound gives
\begin{equation}\label{eq:one}
                 \#\qq(H,R)\ll_\eps H^\eps HR^2.
\end{equation}
Indeed \(\tau(n)=\prod_{q^a\Vert n}(a+1)\ll_\delta n^\delta\) for primes \(q\), since \(a+1\le2^a\le q^{\delta a}\) for all sufficiently large \(q\) and each remaining prime costs a fixed constant. There are \(O(H)\) choices of \(L\), \(O(R^2)\) of \(D\), and at most two roots per polynomial. For related cumulative counts see \cite[Theorem 3]{BBG}.

Rational approximations within $H^{-m+\eps}$ occur infinitely often. At dyadic height $H$ the sum of the $\sigma$-powers of the interval diameters is $O(H^{2-\sigma(m-\eps)})$. This is summable for $\sigma>2/(m-\eps)$, giving the bound $2/m$ as $\eps\downarrow0$.
If $w=v-1$, there are $O(H^3)$ real algebraic centres of degree at most two in a height block. The same argument at direct rate $v$ gives $3/v$.
If $w>v-1$, then $w>m-1$, so \eqref{eq:max} gives $\pi_2=w$. For each sufficiently small $\eps>0$ take infinitely many primitive irreducibles with $|P(x)|\le H^{-w+\eps}$. The closest root cannot be closer than $H^{-v-\eps}$ eventually. By \eqref{eq:taylor} it follows that $\sqrt D\ll H^{v-w+2\eps}$. At $\sqrt D\asymp R$ the root distance is $O(H^{-w+\eps}/R)$. For $0<\sigma\le1$, summing \eqref{eq:one} over dyadic $R$ with this radius gives cost
\[
 \ll_\eps H^{1-\sigma w+O(\eps)}\sum_{R\ll H^{v-w+2\eps}} R^{2-\sigma}
 \ll_\eps H^{1+2(v-w)-\sigma v+O(\eps)} .
\]
For $\sigma>S$ the exponent is negative when $\eps$ is small enough. If $S=1$, the ambient line gives the bound. Thus $S$ is an upper bound even without fixing $m$, and the rational estimate gives the further bound $2/m$.
\label{sec:measure}For the lower bound on the dimension we build a Cantor set. Start with a closed interval of positive length inside $(0,1)$. Fix $\beta=v-w$. At stage $i$ choose $H=H_i$ large enough for Lemma~\ref{lem:local} in each of the finitely many parents. Use the following data, with $R=H^\beta$ in the second row.
\[
\begin{array}{c|c|c|c}
 i & \text{centres}& N_i & t_i\\ \hline
 \text{odd}&\text{reduced fractions}& H^2&m\\
 \text{even}&\text{quadratic roots}& HR^2&v
\end{array}
\qquad l_i=H^{-t_i}\exp(-\sqrt{\log H}).
\]
We have $N_i l_i\to0$ because $m\ge2$ and $1+2\beta\le3\le v$. Take $\log H_i\ge i^2(1+|\log l_{i-1}|+\log H_{i-1})$, with $l_0$ the initial length and $H_0=2$. In each parent $J$ keep $\asymp |J|N_i$ separated centres in its middle half as in the lemma. Once the centres are fixed, give the intervals $y+[l_i,2l_i]$ equal shares of the parent mass. We require that each parent has at least two children and that all gaps at level $i$ are at least $1/(2N_i)$ and larger than $l_i$. The resulting consistent masses define a probability measure $\nu$ on the intersection.

A child $J^\prime$ of $J$ has mass $\ll 1/(l_{i-1}N_i)=H_i^{o(1)}/N_i$. Conditional on $J^\prime$, a test interval of length $\rho\ge1/N_{i+1}$ has mass
\begin{equation}\label{mass}
 \ll\min\{1,\rho/l_i\}.
\end{equation}
In fact it meets at most $O(1+\rho N_{i+1})$ of the $\gg l_iN_{i+1}$ grandchildren of $J$ in $J'$. The measure has no atoms since each child receives at most half of the parent mass.

For $0<d<s$ we have $\nu(J')\ll l_i^d$ uniformly, since $\log N_i\ge s t_i\log H_i$ and the other costs are $o(\log H_i)$. For $l_i\le\rho<l_{i-1}$ a test interval meets at most one parent. If $\rho<1/N_i$ it meets only boundedly many children and has mass $O(l_i^d)$. Otherwise use \eqref{mass} in its parent to get $O(l_{i-1}^d\rho/l_{i-1})=O(\rho^d)$. Summing over a cover shows that every full-measure subset has dimension at least $d$, hence at least $s$.

For packing dimension let a set have positive $\nu$-outer measure $\eta$. It meets at least $\gg\eta l_{i-1}N_i$ children. Place a ball of radius $1/(8N_i)$ at a point of that set in each such child. These balls are disjoint and their total cost at exponent $d<1$ tends to infinity, since $l_{i-1}=N_i^{-o(1)}$. Every countable cover of a full-measure subset has a member of positive outer measure. Thus the definition by packing premeasure gives packing dimension one.

Call a centre selected on a branch if it occurs at any stage of that branch. A quadratic polynomial is selected if either root is selected. In estimating hits by unselected centres we may omit just the current centre, thereby enlarging the set of competitors.

Fix $0<\epsilon<1$. At dyadic competitor height $B$ use either reduced fractions, with $N=B^2$, or quadratic roots with $W\le\sqrt D<2W$, $N=BW^2$, $W$ dyadic. Take $\rho=B^{-\epsilon}/N$ and assign the block to $H_i^{1/10}\le B<H_{i+1}^{1/10}$. Then $\rho\gg B^{-4}\ge H_{i+1}^{-2/5}$, large enough for \eqref{mass}. For a hit by a centre $z$ different from the chosen $y$ we have $0<|y-z|\le2l_i+\rho$. By Proposition~\ref{prop:pair}, the child mass bound and \eqref{mass}, the probability is
\[
 \ll_\delta (H_i B)^\delta N_iN(2l_i+\rho)
 \frac{H_i^{o(1)}}{N_i}\min(1,\rho/l_i)
 \ll_\delta B^{11\delta-\epsilon+o(1)}.
\]
Here $(2l_i+\rho)\min(1,\rho/l_i)\le3\rho$. Choose $\delta<\epsilon/22$. The sum over dyadic $B$ and $O(1+\log B)$ labels converges. The tail bound, followed by intersection over $\epsilon=1/j$, gives almost surely, for every $\epsilon>0$ and every sufficiently large unselected centre,
\[
\begin{aligned}
 |x-z|&\ge H(z)^{-2-\epsilon}&&\text{for rationals},\\
 |x-z|&\ge H(z)^{-1-\epsilon}/D(z)&&\text{for quadratics}.
\end{aligned}
\]
We discard the countably many algebraic points.

Since $D\le5H^2$, the two bounds give direct rates at most two and three. Every unselected primitive irreducible quadratic has absolute value at $x$ at least $\gg_{x,\epsilon} H^{-2-\epsilon}$. Indeed for small values use the nearer root and multiply its distance by $\sqrt D/2$ as in Lemma~\ref{lem:rates}. For other values the estimate is immediate. For the chosen quadratics, $H l_i=o(1)$ makes the linear Taylor term dominant, giving
\[
 |F(x)|\asymp R l_i=H^{-w+o(1)} .
\]
The chosen rational and quadratic distances lie in $[l_i,2l_i]$. Thus $m(x)=m$, $v(x)=v$, $w_2(x)=w$ by \eqref{eq:max}.

To see $\widehat w_2=2$, set $X_i=H_i^{1/2}$. For a nonzero polynomial of height at most $X_i$ the product of the heights of its primitive factors is at most $2X_i$ by \eqref{eq:product}. All selected factors therefore come from earlier stages. Their absolute values are $\gg_x l_{i-1}$ by the distance bound and the Taylor estimate. Every unselected factor of height $h$ has absolute value $\gg_{x,\epsilon} h^{-2-\epsilon}$ by the preceding argument or the rational exclusion. Multiplication gives the uniform lower bound $\gg_{x,\epsilon} l_{i-1}^2(2X_i)^{-2-\epsilon}$, which rules out every exponent above two since $|\log l_{i-1}|=o(\log X_i)$. The reverse inequality follows from $E(T)\ll T^{-2}$.

For the infinite case in Section~\ref{sec:upper-range}, keep $m$ finite and take $R=1$, $t_i=i+3$ at quadratic stages. The growth condition still gives $l_{i-1}^{-1}=H_i^{o(1)}$. The child mass bound and $(2l_i+\rho)\min(1,\rho/l_i)\le3\rho$ are unchanged, so the same exclusion applies. Almost surely the rational rate is $m$ while the chosen quadratic rates and polynomial exponents tend to infinity.
It remains to show that almost every point of the construction has no better simultaneous approximations. We count triples together with their short perpendicular polynomials, which we shall show must eventually be selected quadratics.

\begin{lemma}\label{count}
Suppose $H,Q\ge2$, $1\le R\le H$, $1\le Z\ll Q^2$. Count primitive integral polynomials $F=C+LX+AX^2$ irreducible over $\K$ with $H(F)\as H$, $|A|\as H$, $\sqrt{D(F)}\as R$ and a marked bounded real root. Count with each such $F$ the primitive triples $(q,p,r)$ with $Q\le q<2Q$, $|p|,|r|\ll Q$,
\[
 Cq+Lp+Ar=0,\qquad 0<|p^2-qr|\le Z .
\]
For every $\epsilon>0$ the number of pairs is $O_\epsilon((HQ)^\epsilon HRZ)$. Fixed comparison constants are allowed.
\end{lemma}

\begin{proof}
Use the second form $G=qX^2-2pX+r$. Its content $c$ divides two by primitivity of the triple. Write $G_0=G/c$ and $D=D(F)$, $E=D(G_0)=4(p^2-qr)/c^2$. The mixed invariant is
\[
 k=-2(Lp+Ar+Cq)/c=0.
\]
The resultant is $-DE/4\ne0$. By Lemma~\ref{lem:class}, summing the class weights over these invariants costs at most $(HQ)^\epsilon$ times
\[
 \sum_{D\ll R^2}\sum_{0<|E|\ll Z}\sqrt{\gcd(D,|E|)}
 \ll R^2 Z\sum_{d\ge1}d^{-3/2}\ll R^2 Z ,
\]
by counting multiples of each common divisor $d$. Use the two real roots of $F$ and any root of $G_0$ as the three marked points in Lemma~\ref{lem:orbit}. The first two have separation $\gg R/H$ and the third may be complex. The lemma costs $O((H/R)\log(2HQ))$ per class. Restoring the content and the labels costs a bounded factor. Taking a smaller initial $\epsilon$ absorbs the logarithm.
\end{proof}
\begin{proof}[Proof of Theorem~\ref{main}]

The lower bounds for $\lambda_2$ follow from Section~\ref{sec:elementary}. Take the measure $\nu$ constructed above.
Fix a rational $\ell>L$ and work in a dyadic block $Q\le q<2Q$. Apply Lemma~\ref{short-normal} to a primitive triple satisfying the simultaneous inequalities at exponent $\ell$. The resulting $F$ satisfies $h=H(F)\ll\sqrt Q$ and $|F(x)|\ll h Q^{-1-\ell}$.
In particular $h\to\infty$ as $q\to\infty$, by transcendence.
For sufficiently small $\eta>0$, linear and split polynomials satisfy the estimate from Lemma~\ref{lem:rates}, $|F(x)|/h\gg_{x,\eta} h^{-m-\eta}$. Since $m<2+2\ell$, these alternatives are impossible at large $Q$. An unselected irreducible quadratic would give $h^{-3-\eta}\ll Q^{-1-\ell}$, also impossible since $\ell>1/2$. Thus $F$ is a selected quadratic. If $p^2=qr$ infinitely often, the square denominator argument in Section~\ref{sec:elementary} gives $m\ge2+2\ell$, a contradiction.

Since $|F(x)|\ge h^{-w-\eta}$ eventually, the quadratic stage of $F$ satisfies
\begin{equation}\label{window}
 H^2\ll Q,\qquad Q^{1+\ell}\ll H^{w+1+\eta}.
\end{equation}
Choose the constants in \eqref{window} using the fixed height comparisons and Lemma~\ref{short-normal}. Only the threshold beyond which the window applies depends on $x$. There are $O(\log H)$ dyadic blocks per stage.

For each quadratic stage $i$ and each such block define $E_{i,Q}$ as follows. In every child with centre $y$ and minimal polynomial $F$, take all points satisfying the simultaneous inequalities at exponent $\ell$ for some primitive triple in the block perpendicular to $F$ with nonzero defect. Take the union over the children. These are measurable events since the triples in a block form a finite set. Outside the null set discarded above, every point admitting infinitely many approximations at exponent $\ell$ belongs to infinitely many $E_{i,Q}$, since $h\to\infty$. We estimate $\nu(E_{i,Q})$ under the original measure.

Set $\rho=Q^{-1-\ell}$ and $z=p/q$. The point $x$ lies within $\rho$ of $z$, so $|z-y|\le2l_i+\rho$. Since $H(l_i+\rho)\ll R$, Taylor expansion at the selected root gives
\[
 |F(z)|\ll R(l_i+\rho).
\]
Perpendicularity gives the exact identity $q^2F(p/q)=A(p^2-qr)$. Consequently
\[
 0<|p^2-qr|\le Z=C_0 Q^2(R/H)(l_i+\rho)
\]
for a sufficiently large fixed $C_0$. If $Z<1$ there are no pairs. Otherwise apply Lemma~\ref{count}. By \eqref{window}, $\rho\ge1/N_{i+1}$ eventually. Each marked root determines at most one child at this stage, and the triple specifies a test interval of length $2\rho$. The child mass bound and \eqref{mass} give a hit probability
\begin{align*}
 &\ll_\epsilon (HQ)^\epsilon HRZ\,
       \frac{H^{o(1)}}{HR^2}\min\{1,\rho/l_i\}\\
 &\ll_\epsilon (HQ)^\epsilon H^{o(1)}
        \frac{Q^{1-\ell}}{H}.
\end{align*}
Indeed $(l_i+\rho)\min\{1,\rho/l_i\}\le2\rho$.

For $\ell\ge1$ the last fraction is at most $H^{-1}$. For $\ell<1$ its exponent in $H$ is at most
\[
 \frac{(w+1+\eta)(1-\ell)}{1+\ell}-1.
\]
At $\eta=0$ this is $[w-(w+2)\ell]/(1+\ell)<0$. Choose $\eta$ and then $\epsilon$ sufficiently small to obtain probability $O(H^{-c})$ for some $c>0$. The $O(\log H)$ blocks per stage give a convergent sum since $\log H\ge i^2$. By Borel--Cantelli, almost surely $\lambda_2\le L$ after intersection over rational $\ell>L$. Equality follows from the lower bounds. The covering argument and the Cantor construction above now give both dimensions.
\end{proof}

\begin{proof}[Proof of Corollary~\ref{pair}]
Section~\ref{sec:elementary} gives both inequalities. Set $v=w+1$ and $m=2+2\lambda$. The upper bound gives $m\le v$, and the lower gives $L=\lambda$. Theorem~\ref{main} yields all assertions.
\end{proof}

\begin{proof}[Proof of Corollary~\ref{triple}]
The upper bound $S$ follows from Section~\ref{sec:boundary} without fixing $m$. At $\lambda_0$ take $m=2$ in Theorem~\ref{main}. For $\lambda_0\le\lambda\le v/2-1$ take $m=2+2\lambda\le v$. Then $L=\lambda$, giving the stated lower bound. For $\lambda>1$ the argument in Section~\ref{sec:elementary} forces $m=2+2\lambda$, so this bound is exact. When $v\ge4$, every $\lambda\le1$ satisfies $\lambda\le v/2-1$, and larger $\lambda$ must satisfy it since $m\le v$. If $S\le1/2$ and $\lambda\le1$, the two bounds agree. Finally $S\le3/v\le1/2$ for $v\ge6$.

At $\lambda=1$ take $0<\ell<1$. In a dyadic block $Q\le q<2Q$ there are $O(Q)$ possible $p$ and $O(Q^{1-\ell})$ possible $d=p^2-qr$. Locally restrict $x$ to a compact subinterval of $(0,1)$, so $p\as Q$ and $p^2-d\ne0$ for large $Q$. Then $q\mid p^2-d$ gives $O_\epsilon(Q^\epsilon)$ possible $q$, and $r$ is determined. The intervals of radius $Q^{-1-\ell}$ give dimension at most $(2-\ell)/(1+\ell)$ on summing dyadically and sending $\epsilon$ to zero. Let $\ell$ increase to one and exhaust the interval. This proves the remaining upper bound.
\end{proof}

\section{The upper endpoint and its attainment}\label{sec:upper-range}
This section completes the proof of Theorem~\ref{th:allthree}. Theorem~\ref{main} already gives every $U$ between $U_0$ and $v/2$. It remains to show that larger values satisfy $U\le U_*$ and that each of them occurs. Write $D_{\mathbf n}=p^2-qr$ for the defect of a triple $\mathbf n=(q,p,r)$.

By Lemma~\ref{lem:rates}, $v\ge3$ and $v-1\le w\le v$. For finite $v$, Theorem~\ref{main} gives $U_0$ at $m=2$ and every $U_0\le U\le v/2$ at $m=2U$. Since $U>2$ forces $2U=m\le v$, this settles $v\ge4$.

Lemma~\ref{lem:rates} gives $w=\infty$ exactly when $v=\infty$. Then transference forces $U\ge2$. For finite $U\ge2$ the last paragraph of the Cantor construction in Section~\ref{sec:boundary} realizes $m=2U$ and $v=w=\infty$. This gives $1+\lambda_2\ge U$. Strict inequality would imply $\lambda_2>1$ and hence $m=2+2\lambda_2>2U$. A Liouville number gives $U=\infty$.

\par\medskip\noindent\textit{Necessary inequalities.}\enspace It remains to treat $3\le v<4$ and $v/2<U\le2$. Choose primitive triples $\mathbf n=(q,p,r)$ of increasing denominator with errors at most $q^{1-U+o(1)}$. If $D_{\mathbf n}=0$ on an infinite subsequence, reduction to $b/c$ as in Section~\ref{sec:elementary} gives $m\ge 2U$, a contradiction. We may therefore assume $D_{\mathbf n}\ne0$. Choose $F,G$ as in Lemma~\ref{plane-basis} with $F$ shortest. By passing to a subsequence we may write
\[
\begin{gathered}
 H(F)=q^{a+o(1)},\quad H(G)=q^{b+o(1)},\quad |F(x)|=q^{-\tau+o(1)},\\
 b=1-a,\qquad a\le1/2.
\end{gathered}
\]
Indeed $qP(x)=L_P(qx-p)+A_P(qx^2-r)$ on this plane. Hence $|P(x)|\ll H(P)q^{-U+o(1)}$, so $H(F)\to\infty$ by transcendence. The lower bound $|F(x)|\ge H(F)^{-w-o(1)}$ ensures the logarithmic ratios above are bounded and gives
\[
 U-a\le\tau\le aw,\qquad a\ge U/(w+1)>0 .
\]

If $F$ were linear or split along a subsequence, Lemma~\ref{lem:rates} and its proof would give $|F(x)|/H(F)\ge q^{-am-o(1)}$, impossible since $am\le v/2<U$. Thus $F$ is irreducible quadratic. As $\tau\ge U-a>1$ and $a\le1/2$, Lemma~\ref{lem:rates} gives $|F'(x)|\asymp\sqrt{D(F)}=q^{f+o(1)}$ after extraction and $\tau+f\le av<U$. This forces $f<a$. Since $L_F=F'(x)-2xA_F$ and $C_F=F(x)-xF'(x)+x^2A_F$, we have $|A_F|\asymp H(F)$. Taylor expansion at $x$ and \eqref{plane-eval} now give
\[
 q^{-\tau+o(1)}=|F(p/q)|=|A_F|\,|p^2-qr|/q^2,\qquad
                          \tau+a\le2.
\]
The linear and quadratic error exponents are $f-U$ and $a-2U$, both strictly below $-\tau$.

The identity $F\times G=\mathbf n$ gives
\[
 |A_FG'(x)-A_GF'(x)|=q.
\]
Since $b+f<1$, the term $A_GF'(x)$ is $o(q)$, so $|G'(x)|=q^{b+o(1)}$.

We shall use the following root estimate, which is valid also for linear $P$. If $P'(x)\ne0$ and $|A_PP(x)|=o(|P'(x)|^2)$, rationalizing as in Lemma~\ref{lem:rates} gives a real root at distance $\le 2|P(x)/P'(x)|$. Its height is at most $2H(P)$ by \eqref{eq:product}. A root supplied by this test has unbounded height along a sequence tending to $x$, because only finitely many algebraic numbers of degree at most two have bounded height.

For $G$ the ratio $|A_GG(x)|/|G'(x)|^2$ is at most $q^{-U+o(1)}$. Its root therefore lies within $q^{-U+o(1)}$ of $x$. Thus $U\le bv$ and $a\le1-U/v<1/2$.

To involve the small value of $F$ as well, subtract $kF$ from $G$, with $k$ the nearest integer to $G(x)/F(x)$. The new polynomial $G_1$ satisfies
\[
 |G_1(x)|\le |F(x)|/2,\quad
 H(G_1)\le q^{b+z+o(1)},\quad z=\tau+a-U\ge0 .
\]
Indeed $|k|\le1+q^{b-U+\tau+o(1)}$ and $a\le b$. The derivative correction has size at most $q^{f+o(1)}+q^{b-U+\tau+f+o(1)}=o(q^b)$ with a fixed power saving. Hence $|G_1'(x)|=q^{b+o(1)}$. For the same root test the error ratio is at most $q^{z-b-\tau+o(1)}=o(1)$. The root distance is at most $q^{-\tau-b+o(1)}$. The height of this root is at most $q^{b+z+o(1)}$, so the definition of $v$ gives
\[
 q^{-v(b+z)+o(1)}\le |x-y_1|\le q^{-\tau-b+o(1)}
\]
for the resulting root $y_1$. Thus $\tau+b\le v(b+z)$. Substituting $b=1-a$ and $z=\tau+a-U$ gives the middle inequality in
\begin{equation}\label{eq:constraints}
 a\le1-U/v,\quad vU\le(v-1)(1+\tau)+a,\quad
 \tau\le\min\{aw,2-a\}.
\end{equation}
Substitute $\tau\le aw$ and $a\le1-U/v$ in \eqref{eq:constraints}. This gives
\[
 vU\le v-1+C(1-U/v),\qquad
 (v^2+C)U\le v(C+v-1).
\]
The function $a+(v-1)\min\{aw,2-a\}$ has slopes $C>0$ and $2-v<0$ on either side of $2/(w+1)$. Its global maximum there is $2C/(w+1)$. Thus $vU\le v-1+2C/(w+1)$, proving the last bound in $U_*$.

\par\medskip\noindent\textit{Construction of simultaneous approximants.}\enspace We first check that $U_*\ge v/2$. Subtracting $v/2$ from the second entry of the minimum gives $v(v-1)(w-v+1)/[2(C+v^2)]$. For the third, $C/(w+1)$ increases with $w$, so its smallest difference from $v/2$ occurs at $w=v-1$ and equals $(4-v)(v^2-2v+2)/(2v^2)$.

If $U_0>v/2$, the preceding necessity proof applies to the point with $U=U_0$ given by Theorem~\ref{main}, so $U_0\le U_*$ as well. If $U_*=\max\{U_0,v/2\}$, no additional construction is needed. Otherwise take $\tau=aw$ so that $F$ realizes $w$. We choose the least $a$ allowed by $U\le a+\tau$ and the middle inequality in \eqref{eq:constraints}.

Fix $\max\{U_0,v/2\}<U\le U_*$ and choose
\[
\begin{gathered}
 a=\max\left\{\frac U{w+1},\frac{vU-v+1}{C}\right\},\\
 b=1-a,\quad \tau=aw,\quad z=\tau+a-U,\quad D_0=U-1-b.
\end{gathered}
\]
We shall use the following inequalities
\begin{align}
 &0<a<1/2<b,\quad 1<\tau<U,\quad
 0\le z\le D_0,\quad \tau+a\le2,\label{eq:par1}\\
 &U\le vb,\quad \tau+b\le v(b+z),\quad
 2U\le w+1,\quad b\le b+z\le U-1.\label{eq:par2}
\end{align}
Indeed the second candidate for $a$ is at most $1-U/v$ and $2/(w+1)$ by the bounds in $U_*$. The first candidate also satisfies both inequalities. For the latter this follows from $U\le2$. For the former put $a_0=1-U/v<1/2$. Then
\[
 (v-1)U\le v-1+Ca_0-U=(v-1)(w+1)a_0+2a_0-1.
\]
Since $2a_0-1<0$, division by $(v-1)(w+1)$ gives $U/(w+1)\le a_0$. Thus $a\le1-U/v<1/2$, $\tau\ge U-a>1$ and $\tau\le av<U$. Since $b+z=1+\tau-U$, the inequality $\tau+b\le v(b+z)$ is equivalent to $vU\le v-1+Ca$, which follows from the second lower bound on $a$.

The inequality $z\le D_0$ means $aw\le2U-2$. For the first candidate this is $U\ge U_0$. For the second it is
\[
 [w(v-2)+2]U\ge w(v-1)+2,
\]
which holds at $U_0$ since the difference there is $w^2(v-3)/(w+2)$. Finally $v\le w+1$ gives $U/(w+1)\le 1-U/v\le 1-U/(w+1)$, so $2U\le w+1$.

In particular, $D_0\ge U(w+2)/(w+1)-2>0$. For example, at the upper endpoint $v=w=3$, $U=27/16$, we obtain
\[
 (a,b,\tau,z,D_0)=(7/16,9/16,21/16,1/16,1/8).
\]
Here both $U=vb$ and $\tau+b=v(b+z)$ hold with equality. This is why the estimates below retain the factor $B^{-\epsilon}$ at competitor height $B$.

If $\tau+a=2$, approach $U$ from below through $U_i>\max\{U_0,v/2\}$, recomputing the parameters at each stage. Both candidates for $a$ increase strictly, so $\tau_i+a_i<2$. Otherwise take $U_i=U$. Write $U_\infty$ for the limit and suppress stage indices until needed. At quadratic stage $i$ require $(2-a_i-\tau_i)\log Q_i\ge i^2$. This is possible since $a_i+\tau_i<2$. The quantities $a_i,1/2-a_i,\tau_i-1,U_i-\tau_i,D_{0,i}$ have strictly positive limits by \eqref{eq:par1} and $U_\infty>\max\{U_0,v/2\}$. After discarding finitely many initial stages they have a common positive lower bound. The estimates below use this bound and allow $2-a_i-\tau_i$ to tend to zero.
\par\smallskip
\noindent The basic unit of the construction is a group of triples near a single quadratic root. Write $H$ for the height scale, $R_0$ for the distance scale from the root, $s_0$ for the spacing of the fractions $p/q$ and $l$ for the child length. Put
\[
 H=Q^a,\quad R_0=Q^{-\tau},\quad l=Q^{-U},\quad
 s_0=H/Q^2,\quad K=R_0/s_0=Q^{2-a-\tau}.
\]
For large $Q$ we have $l<s_0<R_0<1/H$, since $s_0/l=Q^{D_0}$, $R_0/s_0=K$ and $HR_0=Q^{a-\tau}$.

We choose discriminant eight so that powers of $3+2\sqrt2$ will supply the triples. Fix an integer $c>18$. For each reduced $p_1/c_1$ in the middle quarter of the parent with $\sqrt H/2<c_1\le\sqrt H$, choose $0\le d_1<c_1$ satisfying $p_1d_1\equiv1\bmod c_1$. Put
\[
   g=\begin{pmatrix}p_1&(p_1d_1-1)/c_1\\c_1&d_1\end{pmatrix},
   \qquad y=g(c+\sqrt2),
\]
where the action is fractional linear. For $v'=c\pm\sqrt2$ we have
\[
 0<p_1/c_1-g(v')=\frac1{c_1(c_1v'+d_1)}<\frac1{4H}.
\]
Thus the roots $y$ lie in the middle half for large $H$, are separated by $3/(4H)$ and number $\gg |I|H$ in a fixed parent $I$ by the rational count. Substitution by $g^{-1}$ in the binary form of $(X-c)^2-2$ preserves primitivity and discriminant. The resulting polynomial $F$ has $A_F=(c_1c+d_1)^2-2c_1^2\asymp H$, $H(F)\asymp H$ and $|F'(y)|=\sqrt8$.

We claim that for each such $F$ there are $\gg K$ distinct primitive triples $\mathbf n=(q,p,r)$ with
\begin{equation}\label{eq:supply-u}
 q\as Q,\quad |p|,|r|\ll Q,\qquad
 \mathbf n\cdot F=0,\qquad |p/q-y|\as R_0.
\end{equation}

Choose coprime integers $n_0\in[\sqrt K,2\sqrt K]$, $m_0\in[\sqrt K/4,\sqrt K/2]$. The rectangle count after Lemma~\ref{lem:local} gives $\gg K$ choices. With the same integer $j$ for all pairs, put $m_1+n_1\sqrt2=(m_0+n_0\sqrt2)(3+2\sqrt2)^j$ with $(3+2\sqrt2)^j\asymp Q^{(\tau-a)/2}$. Such a $j$ exists since successive powers have fixed ratio. One step sends $(m_0,n_0)$ to $(3m_0+4n_0,2m_0+3n_0)$, preserving coprimality. Since $m_0/n_0\in[1/8,1/2]$, the two conjugates have initial moduli $\asymp\sqrt K$ and gain reciprocal factors. Subtracting them and using $\sqrt K Q^{(\tau-a)/2}=Q^{1-a}$ gives
\[
 n_1\as Q/H,\qquad |m_1/n_1-\sqrt2|\as Q^{a-\tau}.
\]
The vector $(n_1,m_1,2n_1)$ is primitive and belongs to the plane of $X^2-2$. Put
\[
 B=\begin{pmatrix}d&c_1\\b_1&a_1\end{pmatrix},
 \quad \begin{pmatrix}a_1&b_1\\c_1&d\end{pmatrix}
 =g\begin{pmatrix}1&c\\0&1\end{pmatrix}.
\]
Send $S=\left(\begin{smallmatrix}n_1&m_1\\m_1&2n_1\end{smallmatrix}\right)$ to $BSB^{\mathsf T}=\left(\begin{smallmatrix}q&p\\p&r\end{smallmatrix}\right)$. This preserves primitivity by the integral inverse. If $M$ is the symmetric matrix of $X^2-2$ in coordinates $(1,X)$, then $\tr(MS)=0$. The matrix of $F$ is $B^{-\mathsf T}MB^{-1}$, so invariance of trace gives $\mathbf n\cdot F=0$. With $u=m_1/n_1$ we have
\[
 q/n_1=d^2+2dc_1u+2c_1^2,\qquad
 p/n_1=db_1+(da_1+c_1b_1)u+2c_1a_1 .
\]
The ratio $p/q$ equals $y$ at $u=\sqrt2$ and has absolute derivative $|d^2-2c_1^2|/(d^2+2dc_1u+2c_1^2)^2\asymp H^{-1}$ near that point, since $c\le d/c_1<c+1$. This gives \eqref{eq:supply-u}. Two distinct primitive triples have cross product a nonzero integral multiple of the primitive $F$. Its last coordinate has modulus at least $|A_F|$, giving spacing $\gg H/Q^2=s_0$ for $p/q$. Keep $\asymp K$ triples per root.

The displacement from $p/q$ will keep a second basis polynomial $G$ away from zero. For each triple take the interval
\[
                   p/q+[M l,(M+1)l]
\]
with a large fixed $M$. Since $D_0>0$ we have $l=o(s_0)$, and $l=o(R_0)$. Everywhere in this interval
\begin{equation}\label{eq:Fsize}
 \begin{gathered}
 |F(x)|\as R_0,\quad |F'(x)|\as1,\quad
 |p^2-qr|\as Q^{2-a-\tau},\\
 \max(|qx-p|,|qx^2-r|)\ll_M Q^{1-U}.
 \end{gathered}
\end{equation}
Indeed $HR_0=o(1)$ gives $|F(p/q)|\asymp R_0$ by Taylor expansion at $y$, and the same holds at $x$. Now use $q^2F(p/q)=A_F(p^2-qr)$ and $|qx^2-r|\le |qx-p||x+p/q|+|p^2-qr|/q$. The last term is $O(Q^{1-a-\tau})$ and $\tau+a\ge U$.

Choose $G$ by Lemma~\ref{plane-basis}. Its components perpendicular and parallel to $F$ have lengths $\asymp Q^b$ and $O(H)$ respectively. Since $b>a$, the basis angle stays away from zero. For $|u-p/q|\le R_0$ we have $|F'(u)|\asymp1$, so the minor $|A_FG'(u)-A_GF'(u)|=q$ gives $|G'(u)|\asymp Q^b$. By \eqref{plane-eval},
$|G(p/q)|\ll Q^{b-a-\tau}\le Q^{b-U}$. Write $c_1'Q^b$ for the derivative lower bound and $c_2'Q^{b-U}$ for this last upper bound. Choose $M>2c_2'/c_1'$ and then $Q$ so large that $(M+1)l<R_0$. The mean value theorem gives
\begin{equation}\label{eq:Gsize}
 |G(x)|\asymp Q^{b-U},\qquad
 |G(x)|\ge(c_1'M-c_2')Q^{b-U}.
\end{equation}
These groups are assembled into a Cantor set as follows. We alternate two kinds of stages inside any initial closed interval of positive length in $(0,1)$. At a quadratic stage use the preceding construction in the middle half of each parent of length $L$. Keep $\as LH$ separated roots in each parent, with $\as K$ children per root.

At a rational stage take the children $y+[Q^{-v},2Q^{-v}]$ for $\asymp LQ^2$ fractions $y$ from Lemma~\ref{lem:local}. At either stage choose $Q=Q_i$ large enough for containment in the parents and for gaps exceeding the common child length.

Divide each parent mass equally among at least two children. Require $\log Q_i\ge i^2(1+\log Q_{i-1})$ and retain the growth condition on $K_i$ at quadratic stages. Since $a_i+\tau_i\ge U_i$, we have $Q_i^{2-U_i}\ge K_i\ge\exp(i^2)$ there. In particular $L^{-1}=Q^{o(1)}$.

Let $\nu$ denote the resulting probability measure. At a quadratic stage a whole group over $y$ has mass $\ll Q^{o(1)}/H$ and a single child mass $\ll Q^{o(1)}/(HK)$. At a rational stage a child has mass $\ll Q^{o(1)}/Q^2$. For any interval of length $\rho\ge Q_{i+1}^{-1/10}$ its measure conditional on a child $I$ of stage $i$ is
\[
                     \ll\min(1,\rho/|I|).
\]
Indeed the next stage distributes mass equally up to fixed factors among groups with spacing $\gg Q_{i+1}^{-a}$ or $\gg Q_{i+1}^{-2}$, respectively. The group diameters are smaller than this spacing. Here $a\ge U/(w+1)>3/10$ and all constants are uniform. Within a quadratic group, the probability conditional on that group is therefore
\begin{equation}\label{eq:two-lengths}
 \ll\min(1,(\rho+s_0)/R_0)\min(1,\rho/l)
 \ll \min(1,Q^{D_0}\rho/R_0).
\end{equation}
Indeed the interval meets $O(1+\rho/s_0)$ of the $\asymp R_0/s_0$ children. Apply the preceding estimate inside each. For $\rho\ge s_0$ this costs $O(\min\{1,\rho/R_0\})$. Only below the spacing $s_0$ can we lose a factor $s_0/l=Q^{D_0}$.

\par\medskip\noindent\textit{Exclusion of better approximations.}\enspace We show that almost surely no unselected rational or quadratic approximates $x$ too well. Assign each sufficiently large dyadic block $B\le H(z)<2B$ to the unique stage with
\begin{equation}\label{eq:assignment}
                   Q_i^{1/100}\le B<Q_{i+1}^{1/100}.
\end{equation}
For rationals $B$ is the denominator scale. For real quadratic irrationals also subdivide into dyadic $W\le\sqrt D<2W$ with $1\le W\ll B$. Fix $0<\epsilon<1/4$. For rationals test intervals of radius $B^{-v-\epsilon}$ and for quadratic roots first use the larger radius
\[
                        \rho=10B^{1-v-\epsilon}/W .
\]
Since $W\le\sqrt D\le\sqrt5 H(P)<2\sqrt5 B$, this radius covers the direct approximation interval of radius $B^{-v-\epsilon}$. By \eqref{eq:assignment}, the radii used below are at least a constant times $B^{-6}\ge Q_{i+1}^{-6/100}$. Factors $Q^{o(1)}$ are $B^{o(1)}$, and a factor $(QB)^\delta$ costs at most $B^{101\delta}$.

As in Section~\ref{sec:boundary}, take $N=B^2$ for rationals and $N=BW^2$ for quadratics. Omit only the current centre and, if quadratic, its conjugate.

Write $(S,r)=(Q^2,Q^{-v})$ at a rational stage and $(S,r)=(H,R_0)$ at a quadratic stage. A hit requires the selected centre and competitor to be within $O(r+\rho)$. Proposition~\ref{prop:pair} gives $\ll_\delta (QB)^\delta SN(r+\rho)$ pairs, using $R=1$ for the chosen quadratics. Each centre carries mass $\ll Q^{o(1)}/S$. Multiply by the conditional interval bound, using \eqref{eq:two-lengths} for a quadratic group. Since $(r+\rho)\min(1,\rho/r)\le2\rho$, the resulting probability is
\begin{equation}\label{eq:coarse}
 \ll_\delta B^{101\delta+o(1)}N\rho
 \begin{cases} Q^{D_0}&\text{at a quadratic stage with }\rho<s_0,\\1&\text{otherwise}.\end{cases}
\end{equation}
By \eqref{eq:coarse} the rational stages cost $\ll_\delta B^{101\delta-\epsilon+o(1)}$. Consider a quadratic stage.

For $\rho\ge s_0$ we have $N\rho\ll B^{-\epsilon}$, and so it remains to consider $\rho<s_0$. For quadratics with $W\le BQ^{-D_0}$ we still have $Q^{D_0}N\rho=10Q^{D_0}B^{2-v-\epsilon}W\le10B^{-\epsilon}$. For rationals with $B^{-v-\epsilon}<s_0$ we have $Q^{D_0}< B^{(v+\epsilon)D_0/(2-a)}$. Since $D_0\le a<1/2$ with a fixed strict margin, $D_0/(2-a)<1/3$. More explicitly,
\[
  B^{2-v-\epsilon}Q^{D_0}\le B^{2-v-\epsilon+(v+\epsilon)/3}
  \le B^{-2\epsilon/3}.
\]

For the remaining quadratic competitors, \eqref{eq:coarse} loses a factor $Q^{D_0}$. We fix a child and count the possible integers $\mathbf n\cdot P$.

For a primitive irreducible quadratic $P$ of height in $[B,2B)$ with a nearby root $y_P$, we need to exclude only the two events
\begin{equation}\label{eq:bad}
 |x-y_P|< B^{-v-\epsilon},
 \qquad |P(x)|< B^{1-2U-\epsilon}.
\end{equation}
The latter implies proximity to some real root within $2B^{1-2U-\epsilon}/W$, as in Lemma~\ref{lem:rates}. Here and in this block estimate $U$ is the stage value. Since $2U>v$, the larger quadratic radius covers both events. In either event $|P(x)|\ll B^{1-v-\epsilon}$, and throughout its test interval $|P'|\ll W$ on the portion under consideration.

It remains to handle $W>BQ^{-D_0}$ and $2B^{1-v-\epsilon}/W<s_0$ at a quadratic stage. In particular $B^{v+\epsilon}\gg Q^{2-a}$. Hence
\[
 Q B^{1-v-\epsilon}=o(1),
\]
since $(2-a)(v-1+\epsilon)>v+\epsilon$ by $a<1/2$ and $v\ge3$. A small value at $x$ forces an integrality constraint. We have
\[
 \mathbf n\cdot P=qP(x)-L_P(qx-p)-A_P(qx^2-r).
\]
The value bound and \eqref{eq:Fsize} give $|\mathbf n\cdot P|\ll QB^{1-v-\epsilon}+BQ^{1-U}$.

Choose a constant $C_0$ bounding the two terms in the dot product estimate, and take $0<c<1/(3C_0)$. For all large $Q$ the first term including $C_0$ is below $1/3$.
\par\smallskip Suppose first that $B\ge c Q^{U-1}$. There are $O(BQ^{1-U})$ possible dot products. Fix $P_2$ in each nonempty plane. For any other $P_1$ in it write $P_1-P_2=kF+jG$. Crossing with $G$ and $F$ gives
\[
 |k|\ll BQ^b/Q=B/H,\qquad |j|\ll BH/Q=B/Q^b.
\]
To improve the second estimate, evaluate derivatives at $p/q$. Their sizes are $O(W+B l)=O(W)$ since $W>BQ^{-D_0}$. The difference of the derivatives is $kF'(p/q)+jG'(p/q)$. The two basis derivatives have magnitudes comparable to $1$ and $Q^b$, respectively. Hence $|j|\ll(W+B/H)/Q^b\ll W/Q^b$, using $B/H\le BQ^{-D_0}<W$. As $W>BQ^{-D_0}\gg Q^{U-1-D_0}=Q^b$ and $B\gg H$, adding one to each integer count changes only its constant. Thus the total count is
\[
 \ll BQ^{1-U}\frac{B}{H}\frac{W}{Q^b}=B^2Wl.
\]
Each polynomial contributes at most two root intervals. Multiplying the count by the conditional bound $\ll \rho/l$ gives $\ll B^2W\rho\ll B^{3-v-\epsilon}$.
\par\smallskip Suppose now that $B<cQ^{U-1}$. Both terms in the integer bound are below $1/3$. Thus the dot product vanishes. Write $P=kF+jG$. We may assume $j\ne0$ by primitivity and the omission of the selected polynomial. Therefore $B\gg Q^b$. Indeed $|j|Q^b\ll B$. Also $B/Q\ll Q^{U-2}=o(1)$, using the imposed growth condition if $U$ tends to two. Thus $|k|/Q^b\ll B/Q=o(1)$, so
\[
 |P'(x)|\as |j|Q^b
\]
throughout the child. At a hit, $|P(x)|\ll B^{1-v-\epsilon}=o(Q^{b-U})$ since $B\gg Q^b$ and $B^{1-v-\epsilon}/Q^{b-U}\ll Q^{U-vb-b\epsilon}\le Q^{-b\epsilon}$. Since $|j|\ge1$ and $|G(x)|\asymp Q^{b-U}$, the triangle inequality in both directions gives $|kF(x)|\asymp |jG(x)|$. The angle bound gives $H(P)\asymp\max\{|k|H,|j|Q^b\}$, so \eqref{eq:Fsize} and \eqref{eq:Gsize} imply
\[
 |k|\as |j|Q^{b+\tau-U},\qquad B\as |j|Q^{b+z}.
\]
Indeed $|k|H\asymp |j|Q^{b+z}$ and $z\ge0$, so the first term in the height maximum is at least a fixed multiple of the second. Put $J_0=B/Q^{b+z}$. A nonempty block has $J_0\gg1$. For $1\le|j|\ll J_0$ there are $O(|j|Q^{b+\tau-U})$ choices of $k$ since $b+\tau-U=b-a+z>0$.

The two root intervals have total length $O(B^{-v-\epsilon})$. By the derivative lower bound the value condition in \eqref{eq:bad} is covered inside the child by a single interval of length $C B^{1-2U-\epsilon}/(|j|Q^b)$ for a fixed sufficiently large $C$. This chosen length is $\gg B^{-6}$ since $|j|Q^b\ll B$. All covering lengths can be tested with the conditional interval estimate, enlarging a shorter intersection with the child to its stated covering length. Dividing the lengths by $l$ leaves a sum of $|j|$ for root intervals and a sum of $1$ for value intervals. These give, respectively,
\[
 \ll B^{-v-\epsilon}Q^{\tau+b}J_0^2,\qquad
 \ll B^{1-2U-\epsilon}Q^\tau J_0 .
\]
Both are $O(B^{-\epsilon})$. For the first, $\tau+b\le v(b+z)$ in \eqref{eq:par2} gives $Q^{\tau+b}J_0^2\le B^vJ_0^{2-v}\ll B^v$. For the second bound use $\tau-b-z=U-1$ to obtain
\[
 B^{1-2U}Q^\tau J_0
 =B^{2-2U}Q^{\tau-b-z}
 =\left(\frac{Q}{B^2}\right)^{U-1}\ll1,
\]
since $B\gg Q^b$ and $b>1/2$.
Both bounds are uniform in the child, so averaging preserves them. In the coarse bounds the worst exponent is $-2\epsilon/3+101\delta+o(1)$. Taking $\delta<\epsilon/1000$ and summing the dyadic estimates, including $O(1+\log B)$ discriminant blocks, gives convergence. By the first Borel--Cantelli lemma almost every branch has only finitely many hits for each fixed $\epsilon$. Intersect over a sequence of positive $\epsilon$ tending to zero. The measure is nonatomic, so we may also discard algebraic points.

The rational stages attain $v$, so almost surely $m=v$. Unselected real quadratic roots have limiting direct rate at most $v$, and unselected primitive irreducible quadratic polynomials have polynomial limsup at most $2U-1$, with $U$ now the limiting parameter. Selected quadratics have direct and polynomial rates tending to $\tau/a=w$ by \eqref{eq:Fsize}. The far conjugate has distance $\asymp H^{-1}$ from $x$. Since $v-1\le w\le v$ and $2U-1\le w$, the desired exponents $w_2=w$, $1+w_2^*=v$ follow. The selected triples already give $1+\lambda_2\ge U$.
Finally we exclude simultaneous exponents larger than $U$. Here $U=U_\infty$, and $U_i$ denotes the value at the quadratic stage of a selected polynomial.

Fix $U'>U$. For a primitive triple $\mathbf n'=(q',p',r')$ with errors at most $(q')^{1-U'}$, Lemma~\ref{short-normal} gives a primitive polynomial $P$ perpendicular to $\mathbf n'$ with
\[
 h=H(P)\ll\sqrt{q'},\qquad |P(x)|/h\ll(q')^{-U'}\ll h^{-2U'} .
\]
Along any infinite sequence $h\to\infty$. On a branch satisfying the preceding exclusions, linear and split polynomials have normalized value $\gg_{x,\epsilon}h^{-v-\epsilon}$. Unselected irreducibles have normalized value $\gg_{x,\epsilon}h^{-2U-\epsilon}$. Since $2U'>2U>v$, all sufficiently large such triples must correspond to a selected $F$. We bound the resulting events under the original measure. At the stage of $F$ we have
\[
       Q^{2a}\ll q'\ll Q^{(U_i+z)/U'},
\]
by \eqref{eq:Fsize}. Since $z\le D_0$ by \eqref{eq:par1} and $U'>U_i$, the upper bound is $o(Q^{1+D_0})$ with a fixed power saving. The selected triple is excluded by $|x-p/q|\ge Ml$. For any other triple the last minor gives
\[
 H/(Qq')\ll|p/q-p'/q'|\ll l+(q')^{-U'} .
\]
Here $Qq'l/H=q'Q^{-1-D_0}=o(1)$, so $(q')^{U'-1}\ll Q^b$. As $U'-1>b$ with a fixed margin, $q'=o(Q)$ and $(q')^{-U'}\gg Q^{-b}/q'\gg s_0$.

Take $B\le q'<2B$ dyadically and put $r_0=B^{-U'}$. For fixed $F$ the centres $p'/q'$ have spacing $\gg H/B^2$ and lie within $O(R_0+r_0)$ of $y$. Since $B\gg H^2$ and $U'>1$, we have $H(R_0+r_0)=o(1)$, so $F'$ stays bounded there. Irreducibility and \eqref{plane-eval} give
\[
 H/B^2\ll |F(p'/q')|=|F(p'/q')-F(y)|\ll R_0+r_0 .
\]
Thus whenever a centre occurs, the spacing count absorbs the additive one. By \eqref{eq:two-lengths} the probability conditional on the group is
\[
       \ll (R_0+r_0)\frac{B^2}{H}\min(1,r_0/R_0)
       \ll B^{2-U'}/H .
\]
For $U'\ge2$ this is at most $1/H$. Otherwise $B\ll Q$ and $2-U'<a$ with a fixed margin, since $D_0=U_i+a-2>0$. The group masses sum to one, so the same bound holds after averaging. All $O(\log Q)$ blocks together have summable probabilities over the stages. Intersecting over rational $U'>U$ proves $1+\lambda_2=U$. This completes the converse and the proof of Theorem~\ref{th:allthree}.

\label{slice}We end the section with the example $v=w=3$ from the introduction. We show that for each $\lambda\in[3/5,11/16]$ the set
\[
 \{x\in(0,1): x\text{ transcendental},\ w_2(x)=3,\ w_2^*(x)=2,\ \lambda_2(x)=\lambda\}
\]
has Hausdorff dimension $1/3$ and packing dimension one. In fact both dimensions persist if we impose $m(x)=3$. The covering argument in Section~\ref{sec:boundary} gives the upper bound $1/3$ without fixing $m$. For $\lambda=3/5$ apply Theorem~\ref{main} with $m=v=w=3$.

For $3/5<\lambda\le11/16$ take $U=1+\lambda$ in the construction above. Now $C=7$ and
\[
 a=\max\{U/4,(3U-2)/7\}=(3U-2)/7\le7/16,\qquad \tau=3a.
\]
Indeed $(3U-2)/7-U/4=(5U-8)/28>0$. In particular $a+\tau\le7/4<2$, so the parameters are fixed. Almost every point for the constructed measure has $m=3$ and the prescribed three exponents. Fix $0<d<1/3$. At a quadratic stage the bounds for the masses of a group and of a child are respectively
\[
 Q^{-a+o(1)}\ll R_0^d,\qquad Q^{\tau-2+o(1)}\ll l^d .
\]
Indeed $R_0=Q^{-3a}$ and $2-\tau\ge11/16>9/16\ge U/3$. At a rational stage each child has mass at most $Q^{-2+o(1)}\ll (Q^{-3})^d$.

An interval of length $\rho$ between the child length and the parent length $L$ meets at most one parent, of mass $\ll L^d$. For $\rho\ge H^{-1}$ at a quadratic stage it meets $O(\rho H)$ of the $\asymp LH$ groups. For $\rho\ge Q^{-2}$ at a rational stage it meets $O(\rho Q^2)$ of the $\asymp LQ^2$ children. In either case its mass is $\ll L^{d-1}\rho\le\rho^d$. Below the rational spacing the child bound suffices since only boundedly many children meet the interval.

Below $H^{-1}$ at a quadratic stage it meets only boundedly many groups. If $\rho\ge s_0$, the first bound in \eqref{eq:two-lengths} gives mass
\[
 \ll R_0^d\min\{1,\rho/R_0\}\le \rho^d
\]
per group. If $\rho<s_0$, it meets only boundedly many children, each of mass $\ll l^d\le\rho^d$. This proves the interval bound at every sufficiently small scale. Summing over covers and letting $d$ increase to $1/3$ gives the Hausdorff lower bound.

Finally, at each rational stage a set of positive outer measure meets $\gg Q^{2-o(1)}$ children spaced by $\gg Q^{-2}$, by the child mass bound. The packing argument of Section~\ref{sec:boundary} gives packing dimension one.

\section{Counting estimates}\label{sec:pairs}
We prove Proposition~\ref{prop:pair} by counting pairs up to simultaneous unimodular substitution and then counting representatives in each class. The class estimates also give Lemma~\ref{count}. At the end of the section we prove the quadratic part of Lemma~\ref{lem:local}.
Homogenize \(M=AX^2+LX+C,\ P=aX^2+\ell X+c\) to \(M(s,t)=As^2+Lst+Ct^2\) and \(P(s,t)=as^2+\ell st+ct^2\). The action on a form is substitution of \(g(s,t)^{\mathsf T}\) for its argument, where \(g\in\G(\Z)\). Put
\[
 D=L^2-4AC,\quad E=\ell^2-4ac,\quad k=L\ell-2Ac-2aC .
\]
The discriminant of \(M+zP\) is \(D+2kz+Ez^2\). It is invariant under the substitution since it is minus four times the determinant of the symmetric coefficient matrix. Hence \(D,E,k\) are invariants. Expansion of the Sylvester determinant gives
\[
 r=\Res(M,P)=(Ac-aC)^2-(A\ell-aL)(Lc-\ell C)
      =\frac{k^2-DE}{4}.
\]
For nonsquare discriminants the estimate below also follows from Bir\'o \cite[Lemma 3.1]{Bir24}. Indeed the square divisor parameter there is the largest \(s\) for which \(s^2\mid\gcd(D,E,k^2)\). Since \(4r=k^2-DE\), we have \(\gcd(D,E,k^2)=\gcd(D,E,4r)\). Thus \(s\le2\sqrt{\gcd(D,E,|r|)}\), and the remaining divisor factors cost \(O_\eps(|r|^\eps)\). His class count and the exact formula in \cite{Biro} concern fixed invariants. We give a direct proof for primitive forms. Its main point is that the determinant of a primitive change of coordinates divides the resultant.

\begin{lemma}\label{lem:class}
For fixed \(D,E,k\) with \(D\ne0\) and \(r\ne0\), the number of simultaneous classes of primitive integral forms is
\[
                 \ll_\eps |r|^\eps\sqrt{\gcd(D,E,|r|)} .
\]
\end{lemma}
\begin{proof}
Fix a pair \(M,P\) with the given invariants, if one exists. Associate to it
\[
 X=\begin{pmatrix}-L&-2C\\2A&L\end{pmatrix},\qquad
 Y=\begin{pmatrix}-\ell&-2c\\2a&\ell\end{pmatrix}.
\]
For \(v=(s,t)^{\mathsf T}\) one has \(\det[v,Xv]=2M(s,t)\) and \(\det[v,Yv]=2P(s,t)\). Direct multiplication gives
\[
             X^2=DI,\quad Y^2=EI,\quad XY+YX=2kI.
\]
Write \(X',Y'\) for a second pair with the same data. We show that
\begin{equation}\label{eq:inter}
                     XG=GX',\qquad YG=GY'
\end{equation}
has a nonsingular integral solution whose four entries have gcd one.

Put $Z=XY-kI$ and $Z'=X'Y'-kI$. Then
$Z^2=(Z')^2=4rI$ and $XZ=-ZX$, $X'Z'=-Z'X'$.
Both $X,X'$ are nonscalar, so in rational cyclic bases $(v,Xv)$
and $(v',X'v')$ both have matrix $\bigl(\begin{smallmatrix}0&D\\1&0\end{smallmatrix}\bigr)$.
In those bases write $X'=X$. If $Z'=-Z$ take $G=X$. Otherwise
take $G=I+ZZ'/(4r)$. The latter is nonzero since its vanishing would give $Z'=-Z$.
Direct multiplication gives $XG=GX$ and $ZG=GZ'$ in either case.
The kernel cannot be a line. Otherwise $X,Z'$ would act on it by
nonzero scalars, contradicting their anticommutation.
Since $Y=X^{-1}(Z+kI)$ and similarly for $Y'$, this gives
\eqref{eq:inter}. Undo the cyclic changes of basis, clear
denominators and divide out the content.

Put \(n=|\det G|\). Taking determinants of the two columns \(Gv,XGv\) and using \eqref{eq:inter} yields
\begin{equation}\label{eq:formG}
           M(Gv)=(\det G) M'(v),\qquad
           P(Gv)=(\det G) P'(v),
\end{equation}
where primes indicate the second pair. For $q^j\Vert n$, at least one column $v_0$ of $G$ has a unit entry modulo $q^j$ by primitivity. The determinant condition makes the other column a multiple of $v_0$ modulo $q^j$. By \eqref{eq:formG} both forms vanish on this line. Complete $v_0$ to a matrix $U$ of determinant one modulo $q^j$ using the unit coordinate. Both transformed leading coefficients vanish modulo $q^j$, so the resultant formula gives $q^j\mid r$. Here $\Res(M\circ U,P\circ U)=(\det U)^4r$ follows over the integers from the discriminant identity before reduction, even at two. Hence $n\mid |r|$.

The lines modulo $q^j$ determine the image modulo $n$ by the Chinese remainder theorem. Since $G\operatorname{adj}G=(\det G)I$, the lattice contains $n\Z^2$ and is the full inverse image of its reduction. Bases of the same image with the same determinant sign differ on the right by an element of $\G(\Z)$. Thus \eqref{eq:formG} gives at most two classes for each choice of lines.

To count lines for $M$, make the leading coefficient a unit by putting one of $(1,0),(0,1),(1,1)$ first in a unimodular basis. At least one of $A,C,A+L+C$ is a unit modulo $q$, since otherwise $q$ divides all three coefficients. A projective zero now has unit second coordinate, so write it as $(s,1)$. Then $(2As+L)^2\equiv D\bmod q^j$, with at most two preimages per square root. There are at most $4\sqrt{\gcd(D,q^j)}$ square roots. Indeed if $q^j\mid D$ then $q^{\lceil j/2\rceil}$ divides the root. Otherwise the valuation must be $2h<j$. Removing $q^{2h}$ leaves a unit square modulo $q^{j-2h}$ with $q^h$ lifts. Two unit roots agree up to sign modulo this power at odd primes, and modulo half this power at two, by factoring their difference of squares. At two one of the sum and difference of odd roots has valuation exactly one.

Taking the smaller bound for $M,P$ at each prime gives $8^{\omega(n)}\sqrt{\gcd(D,E,n)}$ choices, including $E=0$. Here $\omega$ counts distinct primes. Sum over $n\mid |r|$ and use $8^{\omega(|r|)}\le\tau(|r|)^3$ and the divisor estimate from Section~\ref{sec:boundary}.
\end{proof}
Next we bound the number of representatives in one class.
\begin{lemma}\label{lem:orbit}
In one simultaneous class of two quadratic polynomials of respective heights $\asymp H$ and $\asymp B$ with no common root, mark three distinct finite roots $u,v,w$ in a fixed order. Suppose $u,v$ are real, $u$ is bounded, and $|u-v|\gg\ell_0$ for $0<\ell_0\ll1$. Then there are $\ll\ell_0^{-1}\log(2HB)$ representatives. The third root may be complex.
\end{lemma}
\begin{proof}
The quadratic formula bounds all root moduli by $O(H+B)$. Distinct roots of the same form have spacing at least the reciprocal of its height. For roots of different forms the product of the four cross distances, with multiplicity, times the squared leading coefficients is a nonzero integer in modulus. Thus every nonzero distance is bounded below by a reciprocal power of $HB$.

An unmarked class splits into only boundedly many classes with ordered root labels, since there are at most four roots. In each marked class fix one representative in range, with roots $u_0,v_0,w_0$. Write $g(t)=(at+b)/(ct+d)$ for the determinant-one action carrying them to $u,v,w$. Put $U=cu_0+d$, $V=cv_0+d$. Subtracting images gives
\[
 |u-v|=\frac{|u_0-v_0|}{|UV|},\qquad
 |U|^2=\frac{|u_0-v_0||u_0-w_0||v-w|}
 {|v_0-w_0||u-v||u-w|}.
\]
The second formula follows by multiplying the two differences involving $u$ and dividing by the third. Thus $|U|$ has $O(\log(2HB))$ dyadic ranges. For $T\le |U|<2T$ the real slopes $V/U$ have modulus $\ll |u_0-v_0|/(\ell_0 T^2)$. Distinct primitive rows up to sign give slopes separated by at least $|u_0-v_0|/(4T^2)$ since $|UV'-U'V|=|u_0-v_0||cd'-c'd|$. Thus there are $O(1/\ell_0)$ rows. For each, the top row is determined up to integer translations of $u$, with only boundedly many choices.
\end{proof}

\begin{proof}[Proof of Proposition~\ref{prop:pair}]

Take distinct minimal polynomials, the first irreducible quadratic, so $D\ne0$ and $r\ne0$. For a rational second root $p/q$, use the primitive form $(qX-pY)^2$. In this case let $B$ denote the square of the rational height parameter, so the size factor is $B$ and $W=E=0$. The two selected roots and their conjugates give at least three distinct points for Lemma~\ref{lem:orbit}, even with a double root.

Put $\lambda=|y-z|$ and
$\ell=\max(R/H,W/B,\lambda)$. The three displayed entries are,
up to fixed constants, lower bounds for available marked
separations.
\begin{align}
 |r|&\ll \lambda(H\lambda+R)(B\lambda+W)(HB\lambda+BR+HW),\label{eq:pair-r}\\
 |k|&\ll(R+H\lambda)(W+B\lambda).\label{eq:pair-k}
\end{align}
For the first, use the product of the four cross-root distances
in the resultant and bound the conjugate distances by adding
$\sqrt D/|A|$ or $\sqrt E/|a|$ to $\lambda$, where $A,a$
are the leading coefficients. This includes $E=0$.
For the second, translate to $y$ and use
$k=M'(y)P'(y)-2AP(y)$, with $|M'(y)|=\sqrt D$,
$|P'(y)|\ll W+B\lambda$ and $|P(y)|\ll\lambda(W+B\lambda)$.
\par\smallskip\noindent Suppose first that $d\le\min(R/H,W/B)$. Then $W>0$ and $\ell=\max(R/H,W/B)$. By
\eqref{eq:pair-r}--\eqref{eq:pair-k},
$|k|\ll RW$ and $0<|r|\ll RW HB\ell d$.
For each $(r,k)$ the nonzero product $DE=k^2-4r$ has $O_\epsilon((HB)^\epsilon)$ factorizations. At fixed $r$,
take for each $k$ the maximum $w_k$ of
$\sqrt{\gcd(D,E,|r|)}$ over admissible factorizations, zero if none.
Writing $m(h)=\prod_{p^a\Vert h}p^{\lceil a/2\rceil}$, we have
$h\mid k^2$ exactly when $m(h)\mid k$. Since $m(h)\ge\sqrt h$,
\[
 \sum_{0<|k|\ll RW} w_k
 \le \sum_{h\mid |r|}\sqrt h\,
       \#\{0<|k|\ll RW:m(h)\mid k\}
 \ll RW\,\tau(|r|).
\]
Indeed every common divisor of $D,E,|r|$ divides $k^2$.
For $k=0$, $w_0\ll\min(R,W)\ll RW$ since $R,W\ge1$.  To pass from maxima to the full
sum of weights multiply by the factorization bound above.

The number of nonzero $r$ is $O(RW HB\ell d)$, with no additive
constant. Lemmas~\ref{lem:class} and~\ref{lem:orbit} now give
$(HB)^\epsilon HB R^2W^2d$ up to a constant, after absorbing
divisor and logarithmic factors into the arbitrarily small power.

\par\smallskip\noindent Suppose now that $d>\min(R/H,W/B)$. Then \eqref{eq:pair-k} gives $|k|\ll HBd\ell$.
When $W>0$ we also have $HBd\ell\ge RW\ge1$ because $d$ exceeds
the smaller of $R/H,W/B$ and $\ell$ is at least the larger. When $W=0$ we
have $k\ne0$ by $k^2=4r$. Fix $k$.
Some marked separation is $\gg (1+|k|)/(HBd)$. For each of the boundedly many choices of labels, Lemma~\ref{lem:orbit} gives $O(HBd\log(2HB)/(1+|k|))$ representatives per class.

If $W>0$, the sum of the square-root weights of Lemma~\ref{lem:class}
over $D\ll R^2,E\ll W^2$ is at most
\[
 \sum_{h\ge1}\sqrt h\left\lfloor CR^2/h\right\rfloor
                     \left\lfloor CW^2/h\right\rfloor
 \ll R^2W^2,
\]
since $\sum h^{-3/2}<\infty$. If $W=0$, the sum over $D$
is at most
\[
 \sum_{h\mid k^2}\sqrt h\,\lfloor CR^2/h\rfloor
 \ll_\epsilon R^2 (HB)^\epsilon .
\]
Summing $(1+|k|)^{-1}$ over $|k|\ll HB$ costs $O(\log(2HB))$. For a mixed pair we halve the initial $\epsilon$ to allow for the squared height.

If two distinct roots are conjugate then $B\as H$, $W\as R$
and $d\gg R/H$. The individual count $O_\eps(H^{1+\eps}R^2)$
is enough because $H^2R^4d\gg HR^5$.

For distinct reduced fractions $p/q,r/s$ assume $q\as H$, $s\as B$ and $q\le s$ by symmetry. Fix $p/q$. Each integer $j=ps-qr$ with $0<|j|\ll HBd$ fixes $s\bmod q$, hence allows $O(1+B/H)=O(B/H)$ choices of $s$, each determining $r$. Multiplication by $O(H^2)$ proves \eqref{eq:pair}.
\end{proof}
\medskip\label{sec:local}
It remains to prove the quadratic part of Lemma~\ref{lem:local}. We use an elementary argument for a special case of quantitative nondivergence \cite{KM,K}. The polynomial construction is related to that of \cite{Close}.

\begin{proof}[Proof of the quadratic assertion of Lemma~\ref{lem:local}]
Take the middle quarter \(I_{\rm mid}\) of \(I\). For a coefficient column \(v=(C,L,A)^{\mathsf T}\) and \(M(X)=C+LX+AX^2\), put
\begin{equation}\label{e:10}
         T_zv=\big(HR\,M(z),\ R^{-1}M'(z),\ H^{-1}A\big)^{\mathsf T},
          \qquad z\in I_{\rm mid} .
\end{equation}
The determinant is one. We show that on at least half the interval all nonzero vectors of $T_z\Z^3$ have Euclidean length at least $\eta=10^{-6}$. We use the constants
\[
\begin{gathered}
 n_0=\lceil200\eta^{-2}\rceil,\quad C_{\rm rnd}=6\sqrt3 n_0,\\
 M_0=100(1+C_{\rm rnd}),\quad c_*=\eta/10,\quad C_*=10M_0 .
\end{gathered}
\]

For primitive integer vectors taken up to sign consider
\[
\begin{aligned}
 U_v&=T_zv,\\
 V_w&=T_z^{-\mathsf T}w=
 \left(\frac{w_1}{HR},R(w_2-zw_1),H(w_3-2zw_2+z^2w_1)\right)^{\mathsf T}.
\end{aligned}
\]
Each norm has supremum at least one for sufficiently large $H$ depending only on $I$. Indeed the first coordinate of $U_v$ and the last of $V_w$ are nonzero integer polynomials multiplied by factors at least $H$. Interpolation at three fixed points of $I_{\rm mid}$ bounds each polynomial's coefficients by a constant times its supremum.

We use the identities
\[
 U_v\cdot V_w=v\cdot w,\qquad
 U_v\times U_{v'}=T_z^{-\mathsf T}(v\times v'),\qquad
 V_w\times V_{w'}=T_z(w\times w').
\]
The last two follow by taking scalar products with a third transformed vector and using $\det T_z=1$.

If \(f\) is the norm of any member of either family on an interval \(I_{\rm sub}\) where \(\sup f\ge1\), then, for \(0<\xi<1\),
\begin{equation}\label{eq:sublevel}
            |\{z\in I_{\rm sub}:f(z)<\xi\}|\le C_{\rm sub}\sqrt\xi\,|I_{\rm sub}|
\end{equation}
with $C_{\rm sub}=12$. If the small set has length $l>0$,
choose three points at mutual distances at least $l/5$ since two
intervals of radius $l/5$ cannot cover it. Vector Lagrange
interpolation on these points gives $\sup f\le75\xi|I_{\rm sub}|^2/l^2$,
which proves \eqref{eq:sublevel}.

Bisect $I_{\rm mid}$ repeatedly, stopping on each interval $I_*$ where some member $S_{I_*}$ of either family first has supremum norm below one. The stopped intervals have disjoint interiors. On the parent of $I_*$ every member has supremum norm at least one. Applying \eqref{eq:sublevel} on that parent gives
\begin{equation}\label{eq:stopcost}
 |\{z\in I_*:\|S_{I_*}(z)\|<\eta\}|\le 2C_{\rm sub}\sqrt\eta\,|I_*|.
\end{equation}
By continuity these intervals cover all points where some member has norm below $\eta$, apart from possible bisection endpoints.

Fix a stopped interval $I_*$ and write $S=S_{I_*}$. The companions of $S$ are the members of the opposite family whose primitive indices are perpendicular to the index of $S$. If $\|U_v\|<\eta$ at a point of $I_*$, then either $\|S\|<\eta$ or a companion has norm below $\eta$. Indeed, for $S=V_w$ the integer $v\cdot w$ has modulus less than one, so it is zero. For $S=U_{v'}$, either $v=\pm v'$ or the cross product $U_v\times U_{v'}$ is a nonzero integer multiple of a companion and has norm below $\eta$.

For two distinct companions $S_1,S_2$ their integral indices have cross product a nonzero integer multiple of the index of $S$. Our identities give
\[
                    \|S\|\le\|S_1\|\,\|S_2\|.
\]
Repeat the stopping rule inside $I_*$ for the companions alone, allowing $I_*$ itself. In the latter case the first stop gives the required parent bound, so \eqref{eq:stopcost} still applies. Where $\|S\|\ge\eta$, only the chosen companion on a second stopped interval can have norm below $\eta$, by the product inequality. The second stops have disjoint interiors. Adding both costs gives bad length at most $4C_{\rm sub}\sqrt\eta\,|I_*|$. Summing leaves more than half of $I_{\rm mid}$ good.

Fix a good $z$. Averaging over a fundamental parallelepiped of the unimodular lattice $T_z\Z^3$ gives a translate of $[0,n_0)^3$ containing at least $n_0^3$ lattice points. Subtract one point from all of them. The differences lie in the ball of radius $\sqrt3n_0$ and are $\eta$-separated. If coplanar, disjoint disks of radius $\eta/2$ would bound their number by $(1+2\sqrt3 n_0/\eta)^2<n_0^3$. Choose three independent differences.

Subtract $T_z(1,1,1)^{\mathsf T}$ from the target $(0,M_0,M_0)^{\mathsf T}$, expand in twice those differences and round to nearest integers. Adding back gives $T_zv$ with all coefficients odd and error at most $3\sqrt3n_0\le C_{\rm rnd}$. The reduction is $X^2+X+1$, which has no root in $\mathbb F_2$. Thus $M$ is irreducible over $\K$. Write $C_1=C_{\rm rnd}$. We have
\[
 |M(z)|\le C_1/(HR),\qquad |M'(z)/R-M_0|,\ |A/H-M_0|\le C_1 .
\]
Since $M_0>100C_1$, the error $4|AM(z)|\le4(M_0+C_1)C_1/R$ is below half of $M'(z)^2$ even at $R=1$. Hence $M_0R/2\le\sqrt D\le2M_0R$. Recovering $L=M'(z)-2Az$ and $C=M(z)-zM'(z)+Az^2$ gives $M_0H/2\le H(M)\le10M_0H$. The positive-derivative root satisfies
\[
 |y-z|=\frac{2|M(z)|}{M'(z)+\sqrt D}<\frac1{HR^2}.
\]
The content is at most $\|T_zv\|/\eta\le2M_0/\eta$ by the good-point bound applied to the primitive part. Division leaves $|A|\ge\eta H/4$ and $\sqrt D\ge\eta R/4$ for that part.

For large $H$ all these roots lie in the middle half of $I$. A maximal $1/(HR^2)$-separated subset covers the good points with radii $2/(HR^2)$. Their measure is at least $|I|/8$, so the subset has at least $|I|HR^2/32$ members.
\end{proof}

\section{Conclusion}
For a fixed value of $w_2$, every simultaneous exponent allowed by transference occurs. Prescribing $w_2^*$ as well may shorten this interval. In the example $w_2=3$, $w_2^*=2$ from the introduction, each value of $\lambda_2$ in $[3/5,11/16]$ occurs on a set of Hausdorff dimension $1/3$ and packing dimension one.

The dimension need not be constant along the interval. For $w_2=w_2^*=3$, Corollary~\ref{triple} gives dimension $3/4$ at $\lambda=3/5$ and $1/2$ at $\lambda=1$. Between these endpoints we have
\[
 \frac{1}{1+\lambda}\le D_{4,3}(\lambda)
 \le\min\left\{\frac34,\frac{2-\lambda}{1+\lambda}\right\}.
\]
These bounds leave the exact value of $D_{4,3}(\lambda)$ undetermined for $3/5<\lambda<1$.

\backmatter

\section*{Acknowledgements}
OpenAI's ChatGPT assisted with developing mathematical arguments, drafting and revising proofs, searching the literature and checking calculations.

\section*{Declarations}
\noindent\textbf{Funding.} The authors received no funding for this work.\par
\noindent\textbf{Competing interests.} The authors declare that they have no competing interests.\par
\noindent\textbf{Ethics approval and consent to participate.} Not applicable.\par
\noindent\textbf{Data availability.} No datasets were generated or analysed during the current study.\par
\noindent\textbf{Code availability.} Not applicable.\par
\noindent\textbf{Author contributions.} All four authors contributed equally to this work.

\end{document}